\documentclass[11pt,a4paper]{article}
\usepackage{iftex}
\ifpdftex\usepackage[T1]{fontenc}\usepackage[utf8]{inputenc}\fi
\usepackage{lmodern,microtype}
\usepackage{amsmath,amssymb,amsthm}
\usepackage{booktabs,tikz,enumitem}
\usepackage[margin=1in]{geometry}
\usepackage[colorlinks=true,allcolors=blue!60!black]{hyperref}

\newtheorem{theorem}{Theorem}[section]
\newtheorem{lemma}[theorem]{Lemma}

\theoremstyle{definition}
\newtheorem{example}[theorem]{Example}
\numberwithin{equation}{section}

\newcommand{\T}{\mathcal{T}}
\newcommand{\A}{\mathcal{A}}
\newcommand{\IS}{\mathcal{IS}}
\newcommand{\R}{\mathcal{R}}
\newcommand{\F}{\mathcal{F}}
\newcommand{\dist}{\mathrm{dist}}
\newcommand{\tTheta}{\widetilde\Theta}

\title{A non-recursive bijection for\\ $(102,0001,0010,0^k)$-avoiding inversion sequences}
\author{Heesung Shin\thanks{Department of Mathematics, Inha University, 100 Inharo, Michuhol, Incheon, 22212, South Korea. E-mail: \texttt{shin@inha.ac.kr}}}
\date{December 30, 2026}

\begin{document}
\maketitle

\begin{abstract}
For $k\ge3$, we study the inversion sequences that avoid the patterns $102$, $0001$, $0010$ and $0^k$. We construct a bijection between those with $m$ distinct values and the lattice paths from height $k-2$ to height $0$ with $m$ steps $(1,k)$ and $km+k-2$ steps $(1,-1)$ that never go below height $0$. The bijection is not recursive: each value of the sequence gives one block of the path, which is read from the positions of its occurrences. Together with an explicit form of the cycle lemma, this gives a bijective proof of a closed formula for the number of these sequences with $m$ distinct values. We also prove bijectively two refinements of this formula, one by the rank and one by the multiplicity of the maximum.
\end{abstract}

\noindent\textbf{Keywords:} inversion sequences, pattern avoidance, lattice paths, Fuss--Catalan numbers, Raney numbers, cycle lemma

\smallskip
\noindent\textbf{2020 Mathematics Subject Classification:} Primary 05A19; Secondary 05A05, 05A15

\section{Introduction}

An \emph{inversion sequence} of length $n$ is a sequence $e=(e_1,\dots,e_n)$ of integers with $0\le e_i<i$. It \emph{contains} a word $w$ as a pattern if it has a subsequence whose entries are in the same relative order as the letters of $w$, equal letters corresponding to equal entries; otherwise it \emph{avoids} $w$. Let $\IS(w^{(1)},\dots,w^{(s)})$ be the set of inversion sequences of any length that avoid $w^{(1)},\dots,w^{(s)}$, and let $\dist(e)$ be the number of distinct values of $e$.

Pattern avoidance in inversion sequences was introduced by Corteel, Martinez, Savage and Weselcouch \cite{CMSW16} and by Mansour and Shattuck \cite{MS15}; for patterns of length three see also \cite{YL21,Testart25}. Huh, Kim, Seo and Shin \cite{HKSS24,HKSS26} studied $(101,102)$-avoiding and $102$-avoiding inversion sequences by means of $F$-paths and labeled $F$-paths. Kim, Seo and Shin \cite{KSS27} enumerated the $(102,000)$-avoiding ones according to $\dist(e)$ and further statistics. Here we replace $000$, which allows each value at most twice, by weaker conditions. For $k\ge3$ and $m\ge1$ let
\[
\A_{m,k}:=\{e\in\IS(102,0001,0010,0^k):\dist(e)=m\}.
\]
So each value occurs at most $k-1$ times, and if a value occurs at least three times, no larger entry follows its second occurrence. For $k=3$ we have $\A_{m,3}=\{e\in\IS(102,000):\dist(e)=m\}$.

This class was found by Xun-Tuan Su \cite{Su}, who observed that, in order to extend the enumeration from $000$ to $0^k$, the patterns $0001$ and $0010$ have to be avoided as well. Su showed the author a manuscript with a formula for the total number $|\A_{m,k}|$, which is part (1) of Theorem~\ref{thm:intro} below; the proof there is not bijective. (The parameter $k$ of \cite{Su} is our $k+1$, so the last pattern is written $0^{k-1}$ there.) The purpose of this paper is to prove this formula bijectively and to refine it by two statistics, the rank and the multiplicity of the maximum.

Let $f$ be the position of the first $\max(e)$ in $e$, and let $\tau=1$ if $\max(e)$ occurs exactly twice, in adjacent positions, and $\tau=0$ otherwise. We put
\begin{equation}\label{eq:p}
p(e):=f+\tau,\qquad \rho(e):=p(e)-\max(e)-1,
\end{equation}
and call $\rho(e)$ the \emph{rank} of $e$. If $\max(e)$ occurs at most twice, in particular if $k=3$, then $p(e)$ is the position of the first descent of $e$ (or the length of $e$ if there is none), and $\rho(e)$ is the rank of \cite{HKSS26}.

\begin{theorem}\label{thm:intro}
Let $k\ge3$ and $m\ge1$.
\begin{enumerate}[label=(\arabic*),itemsep=2pt]
\item The number of sequences in $\A_{m,k}$ is \[\frac{k-1}{(k+1)m+k-1}\binom{(k+1)m+k-1}{m}.\]
\item For $0\le t\le m$, the number of $e\in\A_{m,k}$ with $\rho(e)=t$ is \[\frac{kt+k-2}{(k+1)m-t+k-2}\binom{(k+1)m-t+k-2}{m-t}.\]
\item For $1\le\ell\le k-1$, the number of $e\in\A_{m,k}$ in which $\max(e)$ occurs exactly $\ell$ times is \[\frac{k+\ell}{(k+1)m+\ell-1}\binom{(k+1)m+\ell-1}{m-1}.\]
\end{enumerate}
\end{theorem}

All three are Raney numbers \cite{Raney60}, that is, of the form
\[
\frac{r}{(k+1)n+r}\binom{(k+1)n+r}{n},
\]
where $(n,r)$ is $(m,\,k-1)$ in (1), $(m-t,\,kt+k-2)$ in (2) and $(m-1,\,k+\ell)$ in (3). For $\ell=1$, (3) is the $k$-Fuss--Catalan number $\frac{1}{km+1}\binom{(k+1)m}{m}$. For $m=1,\dots,5$ the numbers in (1) are $2,9,52,340,2394$ if $k=3$ (A069271 in \cite{OEIS}) and $3,18,136,1155,10530$ if $k=4$.

For $k=3$, the formulas (1), (2) and the case $\ell=1$ of (3) are Corollary~5.3, Theorem~5.1 and Theorem~3.6 of \cite{KSS27}, proved there with generating functions; bijective proofs of the first two were asked for in \cite[Remark~5.4]{KSS27}. Kang, Kim, Kim and Seo \cite{KKKS26} gave the first bijective proofs of Theorems~5.1 and~3.6 of \cite{KSS27}, by a recursive decomposition into full $4$-ary trees, and (1) for $k=3$ can also be deduced from their ordered forests. The construction given here works for all $k\ge3$ and is not recursive.

The idea is as follows. We build $e$ by inserting its values in increasing order. By Lemma~\ref{lem:ins}, the possible insertions of a new maximum depend only on $p$ and $\max$ of the current word. By Lemma~\ref{lem:block}, they correspond to words with $k$ down steps, and the rank of the word is the height of the path, up to scaling. Concatenating these words gives the path (Section~\ref{sec:map}). Although the proof proceeds by induction on the number of values, the map itself is not recursive: the block of a value $v$ is read directly from the entries of $e$ that are at most $v$, without computing any other block. In Section~\ref{sec:count} the paths are counted by cutting them and exchanging the two parts.

All lemmas and theorems of this paper have been formalized and verified in Lean~4. The formalization and Python programs for the bijections are available at \href{https://github.com/ensual/math}{\texttt{github.com/ensual/math}}.

\section{Inserting a new maximum}\label{sec:ins}

Fix $k\ge3$. An \emph{avoider} is an element of $\IS(102,0001,0010,0^k)$, where we also allow the empty word $\varepsilon$, with $\max(\varepsilon):=-1$, $p(\varepsilon):=0$ and $\rho(\varepsilon):=0$. If all copies of the maximum are deleted from an avoider $e\neq\varepsilon$, the result is again an avoider: with $f$ as above, the entries before position $f$ do not move, and an entry after it is smaller than $\max(e)\le f-1$ and moves to a position at least $f$. So every avoider is obtained from $\varepsilon$ by successively inserting copies of a new maximum.

\begin{lemma}\label{lem:ins}
Let $e'$ be an avoider, $v>\max(e')$, $1\le\ell\le k-1$ and $0\le c_1\le\dots\le c_\ell\le|e'|$. Insert a copy of $v$ after the first $c_j$ entries of $e'$, for $j=1,\dots,\ell$. The resulting word is an avoider if and only if
\begin{equation}\label{eq:adm}
v\le c_1\qquad\text{and}\qquad c_\ell\le p(e').
\end{equation}
\end{lemma}
\begin{proof}
The first copy of $v$ is in position $c_1+1$, so $v\le c_1$ is necessary for an inversion sequence, and it is clearly sufficient. For $e'=\varepsilon$ there is nothing else to show. Let $e'\ne\varepsilon$, $M:=\max(e')$, and let $f$ be the position of the first $M$ in $e'$.

As $\ell<k$, no $0^k$ arises. In $102$, $0001$ and $0010$ the largest letter occurs once, so a new occurrence of one of them uses exactly one copy of $v$, as its largest letter. A copy of $v$ after the first $c$ entries creates no such occurrence if and only if
\begin{enumerate}[label=(\alph*),nosep]
\item $e'_1\le\dots\le e'_c$, and
\item no value that occurs at least three times in $e'$ occurs twice among $e'_1,\dots,e'_c$.
\end{enumerate}
We show that this means $c\le p(e')$. Both conditions become stronger as $c$ grows.

They hold for $c=f$: a descent before the first $M$ would give a $102$ in $e'$, and a value violating (b) would be smaller than $M$ and give, with this $M$, a $0001$ or $0010$ in $e'$. Let $c=f+1\le|e'|$. If $e'_{f+1}<M$, then (a) fails. If $e'_{f+1}=M$, then (a) holds, and (b) holds if and only if $M$ occurs exactly twice in $e'$. So $c=f+1$ is allowed if and only if $p(e')=f+1$. In this case $e'_{f+2}<M$ if it exists, and (a) fails for $c=f+2$.
\end{proof}

\section{From sequences to paths}\label{sec:map}

Let $U=(1,k)$ and $D=(1,-1)$, and let $\T_{m,k}$ be the set of paths from height $k-2$ to height $0$ with $m$ steps $U$ and $km+k-2$ steps $D$ that never go below height $0$. We write paths as words in $U$ and $D$.

Consider an insertion as in Lemma~\ref{lem:ins}, satisfying \eqref{eq:adm}. We record it by the numbers
\begin{equation}\label{eq:w}
a:=v-\max(e')\ge1,\qquad w_j:=c_{j+1}-c_j\ \ (1\le j<\ell),\qquad w_\ell:=p(e')-c_\ell .
\end{equation}
All $w_j$ are nonnegative. We call $v$ a \emph{twin} if $\ell=2$ and $w_1=0$. The \emph{block} of $v$ is the word $B=DU^{u_1}\,DU^{u_2}\cdots DU^{u_k}$, where $u=(u_1,\dots,u_k)$ is given by
\begin{equation}\label{eq:block}
\begin{array}{l@{\qquad}l@{\qquad}l}
\ell=1: & u=(0^{k-3},\,a,\,0,\,w_1), & B=D^{k-2}\,U^a\,DD\,U^{w_1};\\[2pt]
\text{$v$ a twin}: & u=(0^{k-2},\,a-1,\,w_2), & B=D^{k-1}\,U^{a-1}\,D\,U^{w_2};\\[2pt]
\text{otherwise}: & u=(0^{k-1-\ell},\,a,\,w_1,\dots,w_\ell), & B=D^{k-\ell}\,U^a\,D\,U^{w_1}\cdots D\,U^{w_\ell}.
\end{array}
\end{equation}

\begin{lemma}\label{lem:block}
Let $e'$ be an avoider of rank $s'$. The map $(v;c_1,\dots,c_\ell)\mapsto B$ is a bijection from the insertions into $e'$ satisfying \eqref{eq:adm}, for all $\ell$, to the words that begin with $D$, contain $k$ letters $D$, and lead from height $k-2+ks$ to height $k-2+ks'$ for some integer $s\ge0$ without going below height $0$. Here $s$ is the rank of the new avoider.
\end{lemma}
\begin{proof}
Every $u\in\mathbb{Z}_{\ge0}^k$ has exactly one of the forms in \eqref{eq:block} with $a\ge1$ and $w_j\ge0$. Indeed, if $u_1=\dots=u_{k-2}=0$, it is the second one. Otherwise let $u_r$ be the first nonzero entry. If $r\le k-3$, it is the third one with $\ell=k-r\ge3$. If $r=k-2$, it is the first one if $u_{k-1}=0$, and the third one with $\ell=2$ if $u_{k-1}>0$. By \eqref{eq:w}, $a$ and the $w_j$ determine $v$ and the $c_j$, and $c_1\le\dots\le c_\ell\le p(e')$ holds automatically. So it remains to express the condition $v\le c_1$ in terms of $u$.

Let $\tau=1$ if $v$ is a twin and $\tau=0$ otherwise, and put $s:=c_1+\tau-v$. If \eqref{eq:adm} holds, this is the rank of the new avoider, whose first maximum is in position $c_1+1$. As $w_1+\dots+w_\ell=p(e')-c_1$ and $p(e')=\max(e')+1+s'$,
\begin{equation}\label{eq:count}
u_1+\dots+u_k=a+(p(e')-c_1)-\tau=s'-s+1 .
\end{equation}
So $B$ has $s'-s+1$ letters $U$ and $k$ letters $D$, and leads from height $k-2+ks$ to $k-2+ks'$. Moreover, $v\le c_1$ means $s\ge\tau$, that is, $s\ge0$, and $s\ge1$ if $u_1=\dots=u_{k-2}=0$. This is the condition that $B$ does not go below $0$: if $s\ge1$, then $B$ starts at height at least $2k-2$ and has only $k$ letters $D$. If $s=0$, then $B$ starts at height $k-2$. It goes below $0$ if it begins with $D^{k-1}$; otherwise a $U$ occurs after at most $k-2$ letters $D$, and the height stays nonnegative.
\end{proof}

Now let $e\in\A_{m,k}$ have the values $v_1<\dots<v_m$. Let $e^{(i)}$ be the word formed by the entries $\le v_i$, let $s_i:=\rho(e^{(i)})$, and let $B_i$ be the block of the insertion $e^{(i-1)}\to e^{(i)}$. Define
\[
\Theta(e):=U^{\rho(e)}\,B_m\,B_{m-1}\cdots B_1\,D^{k-2}.
\]

\begin{theorem}\label{thm:main}
The map $\Theta:\A_{m,k}\to\T_{m,k}$ is a bijection. The path $\Theta(e)$ begins with exactly $\rho(e)$ letters $U$, and it has height $k-2+ks_{i-1}$ after the block $B_i$.
\end{theorem}
\begin{proof}
The initial $U^{s_m}$ leads from height $k-2$ to $k-2+ks_m$. By Lemma~\ref{lem:block}, the blocks then lead through the heights $k-2+ks_{m-1},\dots,k-2+ks_0=k-2$ without going below $0$, and $D^{k-2}$ leads to $0$. There are $km+k-2$ letters $D$, hence $m$ letters $U$, and $\Theta(e)\in\T_{m,k}$. As $B_m$ begins with $D$, the first run of $U$'s has length $\rho(e)$.

Conversely, let $P\in\T_{m,k}$, and let $t$ be the length of its first run of $U$'s. Cutting $P$ after this run and before its $(kj+1)$-st $D$ for $j=1,\dots,m$, we get a unique factorization
\begin{equation}\label{eq:cut}
P=U^t\,B_m\cdots B_1\,Z,
\end{equation}
where each $B_i$ begins with $D$ and has $k$ letters $D$, and $Z$ has $k-2$ letters $D$. The heights at the cuts are nonnegative and congruent to $k-2$ modulo $k$, so $B_i$ leads from $k-2+ks_i$ to $k-2+ks_{i-1}$ with integers $s_i\ge0$. Since $Z$ leads from $k-2+ks_0$ to $0$ with $k-2$ letters $D$, we have $s_0=0$ and $Z=D^{k-2}$. Starting from $\varepsilon$, which has rank $s_0$, Lemma~\ref{lem:block} determines from $B_1,B_2,\dots,B_m$ successively unique avoiders $e^{(1)},\dots,e^{(m)}=e$ of ranks $s_1,\dots,s_m=t$. So $P=\Theta(e)$ for exactly one $e$.
\end{proof}

For the multiplicity of the maximum we change only the part of the path that belongs to the largest value. Let $a$, $c_1$ and $w_1,\dots,w_\ell$ belong to the insertion of $v=\max(e)$ into $e^{(m-1)}$, and define
\[
\tTheta(e):=W\,B_{m-1}\cdots B_1\,D^{k-2},\qquad W:=D^{k-1-\ell}\,U^a\,D\,U^{c_1-v}\,D\,U^{w_1}\cdots D\,U^{w_\ell}.
\]

\begin{theorem}\label{thm:mult}
The map $\tTheta:\A_{m,k}\to\T_{m,k}$ is a bijection, and $\max(e)$ occurs exactly $\ell$ times in $e$ if and only if $\tTheta(e)$ begins with $D^{k-1-\ell}U$.
\end{theorem}
\begin{proof}
Let $e'=e^{(m-1)}$ and $s'=s_{m-1}$. The word $W$ has $k$ letters $D$ and
\begin{equation}\label{eq:W}
a+(c_1-v)+(p(e')-c_1)=p(e')-\max(e')=s'+1
\end{equation}
letters $U$, so it leads from height $k-2$ to $k-2+ks'$. It reaches height $\ell-1\ge0$ before its first $U$, and only $\ell+1$ letters $D$ follow, so it does not go below $0$. With Lemma~\ref{lem:block} we get $\tTheta(e)\in\T_{m,k}$.

Conversely, cut $P\in\T_{m,k}$ before its $(kj+1)$-st $D$ for $j=1,\dots,m$. As before, $P=W\,B_{m-1}\cdots B_1\,D^{k-2}$, and $B_1,\dots,B_{m-1}$ determine an avoider $e'$ of rank $s'$, where $W$ ends at height $k-2+ks'$. Since $W$ starts at height $k-2$, it does not begin with $D^{k-1}$, so
\[
W=D^{k-1-\ell}\,U^a\,D\,U^x\,D\,U^{w_1}\cdots D\,U^{w_\ell}
\]
with unique $1\le\ell\le k-1$, $a\ge1$ and $x,w_j\ge0$. By \eqref{eq:w}, $a$ and the $w_j$ determine $v$ and $c_1\le\dots\le c_\ell\le p(e')$. As $W$ has $s'+1$ letters $U$, comparison with \eqref{eq:W} gives $c_1-v=x\ge0$. So \eqref{eq:adm} holds, and $P=\tTheta(e)$ for exactly one $e$.
\end{proof}

\begin{figure}[ht]
\centering
\begin{tikzpicture}[scale=0.5]
\draw[gray!35] (0,0) grid (22,10);
\draw[->] (0,0)--(22.6,0); \draw[->] (0,0)--(0,10.5);
\foreach \y in {0,2,6,10} \node[left] at (0,\y) {\small\y};
\foreach \x in {1,7,11,16,20} \draw[dashed] (\x,0)--(\x,10.4);
\draw[very thick] (0,2)--(1,6);
\draw[very thick,blue] (1,6)--(3,4)--(4,8)--(6,6)--(7,10);
\draw[very thick,red] (7,10)--(11,6);
\draw[very thick,green!50!black] (11,6)--(12,5)--(13,9)--(16,6);
\draw[very thick,orange!90!black] (16,6)--(20,2);
\draw[very thick] (20,2)--(22,0);
\foreach \p in {(0,2),(1,6),(2,5),(3,4),(4,8),(5,7),(6,6),(7,10),(8,9),(9,8),(10,7),(11,6),(12,5),(13,9),(14,8),(15,7),(16,6),(17,5),(18,4),(19,3),(20,2),(21,1),(22,0)} \fill \p circle (2.8pt);
\node at (0.5,11) {\small$U$}; \node at (4,10.9) {$B_4$}; \node at (9,10.9) {$B_3$}; \node at (13.5,10.9) {$B_2$}; \node at (18,10.9) {$B_1$}; \node at (21,10.9) {$D^{2}$};
\end{tikzpicture}
\caption{The path $\Theta(0,0,1,2,3,2,1,1)$ for $k=4$. At the dashed lines its height is $2+4s_i$, where $(s_4,s_3,s_2,s_1,s_0)=(1,2,1,1,0)$.}\label{fig}
\end{figure}
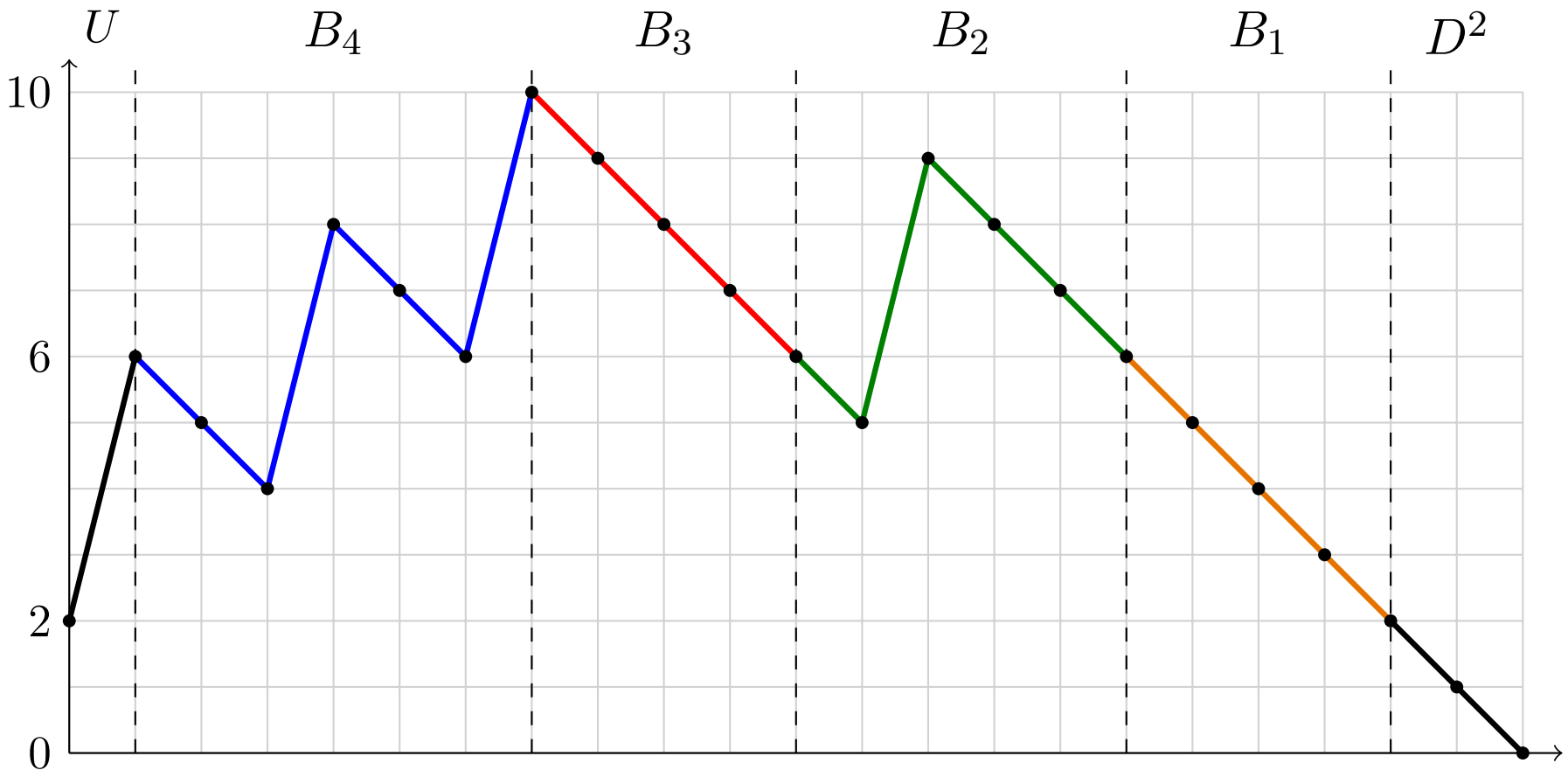

\begin{example}\label{ex}
Let $k=4$ and $e=(0,0,1,2,3,2,1,1)$. The insertions and their blocks are as follows.
\begin{center}
\begin{tabular}{cccccccl}
\toprule
$v_i$ & $e^{(i)}$ & $s_i$ & $p(e^{(i-1)})$ & $(c_j)$ & $a$ & $(w_j)$ & $B_i$\\
\midrule
0 & $\mathbf{0}\mathbf{0}$ & 1 & 0 & $0,0$ & 1 & $0,0$ & $D\,D\,D\,D$ \ (twin)\\
1 & $00\mathbf{1}\mathbf{1}\mathbf{1}$ & 1 & 2 & $2,2,2$ & 1 & $0,0,0$ & $D\,U\,D\,D\,D$\\
2 & $001\mathbf{2}\mathbf{2}11$ & 2 & 3 & $3,3$ & 1 & $0,0$ & $D\,D\,D\,D$ \ (twin)\\
3 & $0012\mathbf{3}211$ & 1 & 5 & $4$ & 1 & $1$ & $D\,D\,U\,D\,D\,U$\\
\bottomrule
\end{tabular}
\end{center}
So $\Theta(e)=U\mid DDUDDU\mid DDDD\mid DUDDD\mid DDDD\mid DD$; see Figure~\ref{fig}. For $\tTheta(e)$, the part $U\,B_4$ is replaced by $W=DDUDUDU$.

Conversely, $e$ is recovered from $\Theta(e)$ by cutting the path as in \eqref{eq:cut} and reading the blocks from right to left. For each block, \eqref{eq:block} gives $\ell$, $a$ and the $w_j$, and \eqref{eq:w} gives $v$ and the $c_j$:
\begin{itemize}[nosep]
\item $B_1=DDDD$ has $u=(0,0,0,0)$, a twin with $a=1$ and $w_2=0$. As $\max(\varepsilon)=-1$ and $p(\varepsilon)=0$, we insert $v=0$ with $(c_j)=(0,0)$ and get $00$.
\item $B_2=DUDDD$ has $u=(1,0,0,0)$, so $\ell=3$, $a=1$ and $(w_j)=(0,0,0)$. As $p(00)=2$, we insert $v=1$ with $(c_j)=(2,2,2)$ and get $00111$.
\item $B_3=DDDD$ is again a twin with $a=1$ and $w_2=0$. As $p(00111)=3$, we insert $v=2$ with $(c_j)=(3,3)$ and get $0012211$.
\item $B_4=DDUDDU$ has $u=(0,1,0,1)$, so $\ell=1$, $a=1$ and $w_1=1$. As $p(0012211)=5$, we insert $v=3$ with $c_1=4$ and get $e=00123211$.
\end{itemize}
\end{example}

\section{Counting}\label{sec:count}

For $n\ge0$ and $r\ge1$ let $N:=(k+1)n+r$. Let $\R(n,r)$ be the set of paths from height $r-1$ to height $0$ with $n$ steps $U$ and $kn+r-1$ steps $D$ that never go below $0$, and let $\F(n,r)$ be the set of all words with $n$ letters $U$ and $kn+r$ letters $D$. So $|\F(n,r)|=\binom Nn$. For $P\in\R(n,r)$ and $0\le i<N$ write $PD=yx$ with $|y|=i$, and define
\[
\Phi(P,i):=(xy,c),\qquad c:=(r-1)-(\text{lowest height of $P$ in its first $i$ steps, start included}).
\]
Thus $\Phi$ appends a $D$, cuts the path after $i$ steps, and exchanges the two parts. The following is an explicit form of the cycle lemma of Dvoretzky and Motzkin \cite{DM47}.

\begin{theorem}\label{thm:cut}
The map $\Phi:\R(n,r)\times\{0,\dots,N-1\}\to\F(n,r)\times\{0,\dots,r-1\}$ is a bijection. Consequently, $|\R(n,r)|=\frac rN\binom Nn$.
\end{theorem}
\begin{proof}
The words $PD$ with $P\in\R(n,r)$ are the words with $n$ letters $U$ and $kn+r$ letters $D$ that, started at height $r$, reach height $0$ for the first time at their end. We call them good.

Let $\Phi(P,i)=(f,c)$ with $PD=yx$ and $f=xy$. Then $0\le c\le r-1$, and $c$ is the depth of $y$, that is, the amount by which $y$ goes below its starting height. Let $h$ be the height after $y$ when $yx$ is started at $r$. As $yx$ is good and $x$ is not empty, $h\ge1$, and $x$ goes down by $h$ for the first time at its end. So, if $f=xy$ is started at $0$, then $x$ ends at the first visit to $-h$, and the lowest height of $f$ is $-d$ with $d=h+c$. Hence $(f,c)$ determines $h=d-c$, then $x$ and $y$, and so $(P,i)$.

Conversely, let $f\in\F(n,r)$ have lowest height $-d$ when started at $0$, and let $0\le c\le r-1$. As $f$ ends at $-r$, we have $d\ge r$, and $h:=d-c$ satisfies $1\le h\le d$. Paths go down by single steps, so $f$ visits $-h$. Write $f=xy$, where $x$ ends at the first visit to $-h$. Then $y$ has depth $d-h=c$. Started at $r$, the word $yx$ stays at height at least $r-c\ge1$ during $y$, and then $x$ leads from $h$ to $0$, reaching $0$ for the first time at its end. So $yx$ is good, and $\Phi$ maps the corresponding pair to $(f,c)$.
\end{proof}

For example, let $k=3$, $n=r=2$ and $P=DUDDUDDDD$. For $i=4$ we get $y=DUDD$, $x=UDDDDD$ and $\Phi(P,4)=(UDDDDDDUDD,1)$. Conversely, $f=UDDDDDDUDD$ has lowest height $-3$ and first visits $-(3-1)=-2$ after $6$ steps.

\begin{proof}[Proof of Theorem~\ref{thm:intro}]
In each case we remove a fixed prefix from the paths and apply Theorem~\ref{thm:cut} to what remains.
\begin{center}
\begin{tabular}{cllcl}
\toprule
 & sequences & paths in $\T_{m,k}$ & height after prefix & remainder\\
\midrule
(1) & all $e\in\A_{m,k}$ & $\Theta(e)$, no prefix & $k-2$ & $\R(m,\,k-1)$\\
(2) & $\rho(e)=t$ & $\Theta(e)=U^tD\,\cdots$ & $kt+k-3$ & $\R(m-t,\,kt+k-2)$\\
(3) & $\ell$ copies of $\max(e)$ & $\tTheta(e)=D^{k-1-\ell}U\,\cdots$ & $k+\ell-1$ & $\R(m-1,\,k+\ell)$\\
\bottomrule
\end{tabular}
\end{center}
The correspondences between the second and the third column are Theorems~\ref{thm:main} and~\ref{thm:mult}. The prefixes do not go below height $0$. The remaining part has $m$, $m-t$ and $m-1$ steps $U$, respectively, ends at height $0$, and is otherwise arbitrary, so it ranges over $\R(n,r)$, where $r-1$ is the height after the prefix. The formulas follow from $|\R(n,r)|=\frac rN\binom Nn$ with $N=(k+1)n+r$, and composing with $\Phi$ gives explicit bijections for them.
\end{proof}

\section*{Acknowledgements}

The author thanks Xun-Tuan Su for sharing the manuscript \cite{Su}, and Seunghyun Seo for giving an overview of related research and for keeping the author informed about ongoing work in this area.

\section*{Use of AI tools}

An AI assistant (Claude, Anthropic) was used in developing the constructions and proofs, in computer verification, including the formalization in Lean, and in writing this manuscript. The author has checked all proofs and takes full responsibility for the content.


{\small
\begin{thebibliography}{99}
\setlength{\itemsep}{0pt}

\bibitem{CMSW16}
Sylvie Corteel, Megan A. Martinez, Carla D. Savage, and Michael Weselcouch,
\emph{Patterns in inversion sequences I},
Discrete Math.\ Theor.\ Comput.\ Sci.\ \textbf{18} (2) (2016), 2.

\bibitem{DM47}
Aryeh Dvoretzky and Theodore S. Motzkin,
\emph{A problem of arrangements},
Duke Math.\ J.\ \textbf{14} (2) (1947), 305--313.

\bibitem{HKSS24}
JiSun Huh, Sangwook Kim, Seunghyun Seo, and Heesung Shin,
\emph{Bijections on pattern avoiding inversion sequences and related objects},
Adv.\ Appl.\ Math.\ \textbf{161} (2024), 102771.
\url{https://doi.org/10.1016/j.aam.2024.102771}

\bibitem{HKSS26}
JiSun Huh, Sangwook Kim, Seunghyun Seo, and Heesung Shin,
\emph{On $102$-avoiding inversion sequences},
Electron.\ J.\ Combin.\ \textbf{33} (2) (2026), P2.10.
\url{https://doi.org/10.37236/14296}

\bibitem{KKKS26}
Soon-Yi Kang, Sangwook Kim, Seonkyung Kim, and Seunghyun Seo,
\emph{$(102,000)$-avoiding inversion sequences: bijections with $4$-ary trees and refined enumeration},
preprint (2026), arXiv:2612.03228v1.
\url{https://arxiv.org/abs/2612.03228}

\bibitem{KSS27}
Sangwook Kim, Seunghyun Seo, and Heesung Shin,
\emph{On $(102,000)$-avoiding inversion sequences},
Discrete Math.\ \textbf{350} (2027), 115348.
\url{https://doi.org/10.1016/j.disc.2026.115348}

\bibitem{MS15}
Toufik Mansour and Mark Shattuck,
\emph{Pattern avoidance in inversion sequences},
Pure Math.\ Appl.\ (PU.M.A.) \textbf{25} (2) (2015), 157--176.

\bibitem{OEIS}
OEIS Foundation Inc.,
\emph{The On-Line Encyclopedia of Integer Sequences},
published electronically at \url{https://oeis.org}.

\bibitem{Raney60}
George N. Raney,
\emph{Functional composition patterns and power series reversion},
Trans.\ Amer.\ Math.\ Soc.\ \textbf{94} (1960), 441--451.

\bibitem{Su}
Xun-Tuan Su,
\emph{On $(102,0^{k-1},0001,0010)$-avoiding inversion sequences},
unpublished manuscript (2026), personal communication, November 24, 2026.

\bibitem{Testart25}
Benjamin Testart,
\emph{Completing the enumeration of inversion sequences avoiding one or two patterns of length $3$},
Electron.\ J.\ Combin.\ \textbf{32} (4) (2025), P4.46.

\bibitem{YL21}
Chunyan Yan and Zhicong Lin,
\emph{Inversion sequences avoiding pairs of patterns},
Discrete Math.\ Theor.\ Comput.\ Sci.\ \textbf{22} (1) (2020--2021), 23.

\end{thebibliography}}
\end{document}